\documentclass[11pt,a4paper,reqno,oneside]{amsart}
\usepackage[width=164mm,height=254mm,centering,headheight=14pt,headsep=7mm]{geometry}
\usepackage{mathtools,amssymb,bm}
\usepackage{microtype}
\usepackage[hidelinks,bookmarksnumbered]{hyperref}
\hypersetup{pdftitle={A regularity criterion for the 3D Navier-Stokes equations via one directional derivative of the velocity},
 pdfauthor={Hui Chen, Xin Chen and Ting Zhang},
 pdfsubject={Regularity of the three-dimensional incompressible Navier-Stokes equations},
 pdfkeywords={Navier-Stokes equations, directional derivative, regularity, pressure, horizontal slices}}

\newtheorem{theorem}{Theorem}[section]
\newtheorem{lemma}[theorem]{Lemma}
\numberwithin{equation}{section}

\newcommand{\eqdef}{\mathrel{\overset{\mathrm{def}}{=}}}
\newcommand{\norm}[1]{\left\|#1\right\|}
\newcommand{\R}{\mathbb R}
\newcommand{\pd}{\partial}
\newcommand{\lec}{\lesssim}
\newcommand{\dx}{\,\mathrm{d}x}
\newcommand{\dy}{\,\mathrm{d}y}
\newcommand{\dtau}{\,\mathrm{d}\tau}
\newcommand{\dxi}{\,\mathrm{d}\xi}
\newcommand{\dd}{\,\mathrm{d}}
\newcommand{\divh}{\operatorname{div}_h}
\newcommand{\diver}{\operatorname{div}}
\newcommand{\eps}{\varepsilon}
\newcommand{\doi}[1]{\href{https://doi.org/#1}{\mbox{doi:\,#1}}}
\allowdisplaybreaks[2]
\begin{document}
\title[A regularity criterion via one directional derivative]{A regularity criterion for the
3D Navier--Stokes equations via
one directional derivative of the velocity}
\author[H. Chen]{Hui Chen}%
\address[H. Chen]
{School of Science, Zhejiang University of Science and Technology, Hangzhou 310023, China}
\email{chenhui@zust.edu.cn}

\author[X. Chen]{Xin Chen}
\address[X. Chen]{School of Mathematical Sciences, Zhejiang University, Hangzhou 310027, China}
\email{22535003@zju.edu.cn}

\author[T. Zhang]{Ting Zhang}
\address[T. Zhang]{School of Mathematical Sciences, Zhejiang University, Hangzhou 310027, China}
\email{zhangting79@zju.edu.cn}

\date{}
\subjclass[2020]{Primary 35Q30, 35B65. Secondary 76D03}
\keywords{Navier--Stokes equations, regularity criterion, directional derivative,
horizontal slice energy, pressure estimates}

\begin{abstract}
Let $\frac2p+\frac3q=2$ with $\frac32<q\leq \infty$. We prove that a strong solution
$\bm{u}$ of the 3D incompressible Navier--Stokes equations extends beyond
$T$ if $\pd_3\bm{u}\in L^p(0,T;L^q(\R^3))$.
The criterion is new for $6<q\leq\infty$.
\end{abstract}
\maketitle

\section{Introduction}

We consider the Cauchy problem for the three-dimensional incompressible
Navier--Stokes equations in $\R^3\times(0,\infty)$,
\begin{equation*}\tag{NS}\label{NS}
 \left\{
 \begin{aligned}
 &\pd_t\bm{u}+(\bm{u}\cdot\nabla)\bm{u}-\Delta\bm{u}+\nabla\pi=0,\\[3pt]
 &\diver\bm{u}=0,\\[3pt]
 &\bm{u}|_{t=0}=\bm{u}_0,
 \end{aligned}
 \right.
\end{equation*}
where $\bm{u}=(u_1,u_2,u_3)$ and $\pi$ denote the velocity field and the
pressure, respectively. These equations describe the flow of an
incompressible viscous fluid.

The classical Ladyzhenskaya--Prodi--Serrin criterion
\cite{Ladyzhenskaya,Prodi,Serrin63} states that a solution
$\bm{u}$ is regular in $(0,T]$ provided that
\[
 \bm{u}\in L^p(0,T;L^q(\R^3)),\qquad
 \frac2p+\frac3q=1,\quad 3<q\leq\infty.
\]
Escauriaza--Seregin--\v{S}ver\'ak~\cite{ESSback,ESS} settled the endpoint
case $q=3$. The corresponding regularity criterion for the velocity gradient is
\[
 \nabla\bm{u}\in L^p(0,T;L^q(\R^3)),\qquad
 \frac2p+\frac3q=2,\quad \frac32<q\leq\infty.
\]
This criterion for $\frac32<q<\infty$ is due to Beir\~ao da Veiga~\cite{BdV}, and the endpoint $q=\infty$ follows from 
Kozono--Taniuchi~\cite{KT}.

In the past decades, much attention has been devoted to regularity criteria involving only
some components of the velocity or its gradient \cite{CT,FQ,Qian}.
In particular, the works of Chemin--Zhang~\cite{CZ},
Chemin--Zhang--Zhang~\cite{CZZ} and Han--Lei--Li--Zhao~\cite{HLLZ}
yield the following critical regularity criterion in terms of one
velocity component
\[
 u_3\in L^p(0,T;\dot H^{\frac12+\frac2p}(\R^3)),\qquad
 2\leq p<\infty.
\]
Chae--Wolf~\cite{CW} proved regularity under the condition
\[
 u_3\in L^p(0,T;L^q(\R^3)),\qquad
 \frac2p+\frac3q<1,\quad 3<q\leq\infty.
\]
Subsequently, Wang--Wu--Zhang~\cite{WWZ} obtained the scaling-invariant
criterion
\[
 u_3\in L^{p,1}(0,T;L^q(\R^3)),\qquad
 \frac2p+\frac3q=1,\quad 3<q<\infty,
\]
where $L^{p,1}$ denotes the Lorentz space in the time variable and is crucial for summing the local energy estimates over dyadic scales.

In this paper, we study a regularity criterion involving one directional
derivative of the velocity. Kukavica--Ziane~\cite{KZ07} proved regularity
of solutions under the condition
\[
 \pd_3\bm{u}\in L^p(0,T;L^q(\R^3)),\qquad
 \frac2p+\frac3q=2,\quad \frac94\leq q\leq3.
\]
For improvements of the lower bound on $q$, see
\cite{Cao2010,Namlyeyeva2020,Zhang2018}.
Skal\'ak~\cite{Skalak20,Skalak21} extended the range to
$\frac32<q\leq\frac{19}{6}$, and Chen--Fang--Zhang~\cite{CFZ}
further extended it to $\frac32<q\leq6$.

The remaining range $6<q\leq\infty$ is challenging.
Giang--Khai~\cite{GK} proved regularity under the condition
\[
 \pd_3\bm{u}\in L^p(0,T;L^q(\R^3)),\qquad
 \frac2p+\frac3q=\frac{11}{6}+\frac1q,\quad 6<q<\infty.
\]
Skal\'ak~\cite[Theorem~1 and Remark~1]{Skalak} improved this bound
for sufficiently large $q$. For $\frac2p+\frac3q=2$ with $6<q<\infty$, two earlier criteria impose
additional conditions in time: Kukavica--O\.za\'nski~\cite{KO}
proved that a solution $\bm{u}$ is regular
if, for some $\alpha>1$,
\[
 \norm{\pd_3\bm{u}}_{L^p(I;L^q(\R^3))}
 \leq C\left(\log\frac{T}{|I|}\right)^{-\alpha}
\]
for every interval $I\subset(0,T)$ with $0<|I|<T/2$, where $C$ is
independent of $I$; Chen--Le--Qian~\cite{CLQ} obtained regularity under
the Lorentz space condition
\[
 \pd_3\bm{u}\in L^{p,1}(0,T;L^q(\R^3)).
\]

In this paper, we establish the critical Lebesgue criterion for $6<q\leq\infty$. Together with
\cite[Theorem~1]{CFZ}, we obtain the following result.

\begin{theorem}\label{main}
Let $\frac2p+\frac3q=2$ with $\frac32<q\leq \infty$. Suppose that
$\bm{u}\in C([0,T);H^1(\R^3))$ is a strong solution of \eqref{NS}
for some $0<T<\infty$.
If
\begin{equation}\label{keyRC}
 \pd_3\bm{u}\in L^p(0,T;L^q(\R^3)),
\end{equation}
then $\bm{u}$ can be continued beyond $T$.
\end{theorem}

For $q>6$, the standard energy estimates used in \cite{CFZ} no longer
close under condition \eqref{keyRC}. We are thus led to consider the evolution
of the kinetic energy on each horizontal plane. Integrating the local
energy identity in $x_h=(x_1,x_2)$ gives
\[
 (\pd_t-\pd_3^2)\norm{\bm{u}}_{L^2_h}^2
 +2\norm{\nabla\bm{u}}_{L^2_h}^2
 =-\pd_3\int_{\R^2}u_3\big(|\bm{u}|^2+2\pi\big)\dd x_h .
\]
The main difficulty has been to control the vertical flux term on
the right-hand side. Our approach couples this equation with an energy
inequality for the third velocity component, obtained by testing its
equation with a time-dependent truncation of $u_3$.
This allows us to bound $\norm{\bm{u}}_{L^2_h}^2$ uniformly in
$x_3$ and $t$. In fact, our estimates hold for the entire range  $q>3$.

The rest of the paper is organized as follows.
In Section~\ref{prelim}, we derive pressure estimates
on horizontal planes and an energy inequality for
a time-dependent truncation of $u_3$.
In Section~\ref{apriori}, we establish a uniform bound
for the kinetic energy on horizontal planes.
In Section~\ref{last}, we couple the energy estimates
for $\nabla\bm{u}$ and $\nabla\bm{u}_h$ to complete
the proof of Theorem~\ref{main}.

\section{Notation and preliminaries}\label{prelim}

We write $x=(x_h,x_3)$ with $x_h=(x_1,x_2)$. Set $\bm{u}_h=(u_1,u_2)$ and
$\nabla_h=(\pd_1,\pd_2)$. We denote by $\norm{f}_{L^r}$ and
$\norm{f}_{L^r_h}$ the norms on $\R^3$ and on $\R^2$ with respect to
$x_h$, respectively. In $L^a_vL^b_h$ we take the $L^b$ norm in $x_h$
first and then the $L^a$ norm in $x_3$. In particular,
\[
 \norm{f}_{L^\infty_vL^r_h}
   \eqdef \mathop{\rm ess\,sup}_{x_3\in\R}
     \norm{f(\cdot,x_3)}_{L^r_h}.
\]
We use $X\lesssim Y$ to denote $X\le CY$, where $C$ is a positive
constant which may depend on $q$. We denote by $r'$ the conjugate
exponent of $r$.

In what follows, we assume $\frac2p+\frac3q=2$ with $3<q\leq\infty$.

\newpage
\begin{lemma}\label{trace}
If $g(\cdot,x_3)\in W^{1,q'}(\R^2)$, then
\begin{equation}\label{traceg}
 \left|\int_{\R^2}\pd_3u_3(x_h,x_3)g(x_h,x_3)\dx_h\right|
 \lesssim \norm{\pd_3\bm{u}}_{L^q}
 \norm{g}_{L^{q'}_h}^{1-\frac1q}\norm{\nabla_h g}_{L^{q'}_h}^{\frac1q}.
\end{equation}
In particular, if $f(\cdot,x_3)\in H^1(\R^2)$, then
\begin{equation}\label{tracef}
 \left|\int_{\R^2}\pd_3u_3(x_h,x_3)f^2(x_h,x_3)\dx_h\right|
 \lesssim \norm{\pd_3\bm{u}}_{L^q}
 \norm{f}_{L^2_h}^{2-\frac3q}\norm{\nabla_h f}_{L^2_h}^{\frac3q}.
\end{equation}
The constants above are independent of $x_3$.
\end{lemma}

\begin{proof}
For $q=\infty$ both bounds follow from H\"older's inequality.
For $3<q<\infty$, fix $x_3$ and write
\begin{equation}\label{average}
 \overline{v}(x_h)\eqdef\frac1\delta
\int_{x_3}^{x_3+\delta}v(x_h,\xi)\dxi,\qquad \delta>0.
\end{equation}
Since $\pd_3u_3=-\divh\bm{u}_h$, we have
\[
 \pd_3u_3=\overline{\pd_3u_3}
 -\divh\big(\bm{u}_h-\overline{\bm{u}_h}\big).
\]
Multiplying by $g(x_h,x_3)$ and integrating by parts in $x_h$, we obtain
\[
 \int_{\R^2}\pd_3u_3\,g\dx_h
 =\int_{\R^2}\overline{\pd_3u_3}\,g\dx_h
 +\int_{\R^2}\big(\bm{u}_h-\overline{\bm{u}_h}\big)\cdot\nabla_h g\dx_h .
\]
Only the velocity and its derivative are averaged. By H\"older's
inequality, we infer
\begin{align*}
 \norm{\overline{\pd_3u_3}}_{L^q_h}
 &\leq \delta^{-\frac1q}\norm{\pd_3u_3}_{L^q},\\[3pt]
 \norm{\bm{u}_h-\overline{\bm{u}_h}}_{L^q_h}
 &\leq \int_{x_3}^{x_3+\delta}\norm{\pd_3\bm{u}_h(\cdot,\xi)}_{L^q_h}\dxi
 \leq \delta^{1-\frac1q}\norm{\pd_3\bm{u}_h}_{L^q}.
\end{align*}
Consequently,
\[
 \left|\int_{\R^2}\pd_3u_3\,g\dx_h\right|
 \le \norm{\pd_3\bm{u}}_{L^q}
 \left(\delta^{-\frac1q}\norm{g}_{L^{q'}_h}
 +\delta^{1-\frac1q}\norm{\nabla_h g}_{L^{q'}_h}\right).
\]
% ===================== EDIT 1 BEGIN =====================
% Lemma 2.1. Exclude the zero case before choosing delta.
We may assume without loss of generality that $g\not\equiv 0$.
Since $\norm{\nabla_h g}_{L^{q'}_h}>0$, we can choose
\[
 \delta=\frac{\norm{g}_{L^{q'}_h}}{\norm{\nabla_h g}_{L^{q'}_h}}
\]
to balance the two terms in parentheses and obtain \eqref{traceg}.
% ===================== EDIT 1 END =======================

Taking $g=f^2$ in \eqref{traceg}, then using H\"older's inequality and  Gagliardo--Nirenberg inequality, we obtain
\begin{align*}
 \left|\int_{\R^2}(\pd_3u_3)f^2\dd x_h\right|
&\lesssim\norm{\pd_3\bm{u}}_{L^q}\norm{f^2}_{L^{q'}_h}^{1-\frac1q}
\norm{\nabla_h f^2}_{L^{q'}_h}^{\frac1q}\\[3pt]
&\lesssim\norm{\pd_3\bm{u}}_{L^q}\left(\norm{f}_{L^2_h}^{2-\frac{2}{q}}\norm{\nabla_h f}_{L^{2}_h}^{\frac{2}{q}}\right)^{1-\frac1q}\cdot\left(\norm{f}_{L^{2}_h}^{1-\frac2q}\norm{\nabla_h f}_{L^2_h}^{1+\frac2q}\right)^{\frac1q}\\[3pt]
&\lesssim \norm{\pd_3\bm{u}}_{L^q}\norm{f}_{L^2_h}^{2-\frac3q}
\norm{\nabla_h f}_{L^2_h}^{\frac3q},
\end{align*}
which leads to \eqref{tracef}.
\end{proof}

Next, we control the terms involving pressure $\pi$. Taking the divergence of \eqref{NS} gives
\begin{equation*}
	\pi=(-\Delta)^{-1}\sum_{i,j=1}^3\pd_i\pd_j(u_i u_j).
\end{equation*}
Since $\pd_3^2=\Delta-\Delta_h$, we write 
\begin{equation}\label{pi-decom}
	\pi=\pi_1+\pi_2,
\end{equation}
where
\[
\pi_1\eqdef-u_3^2,\qquad
\pi_2\eqdef(-\Delta)^{-1}\left(
\sum_{i,j=1}^2\pd_i\pd_j(u_i u_j)
+2\sum_{i=1}^2\pd_i\pd_3(u_i u_3)-\Delta_h(u_3^2)\right).
\]
\begin{lemma}
For  $3<q\leq \infty$ and any $\eps>0$, we have
\begin{equation}\label{pi1}
	\left|\int_{\R^2} u_3\cdot\pd_3\pi_1\dx_h\right|+	\left|\int_{\R^2} \pd_3u_3\cdot\pi_1\dx_h\right|
	\leq\eps\norm{\nabla_h \bm{u}}_{L^2_h}^2+C_\eps\norm{\pd_3\bm{u}}_{L^q}^p
	\norm{\bm{u}}_{L^\infty_vL^2_h}^2.
\end{equation}
\end{lemma}
\begin{proof}
	By using \eqref{tracef}, we obtain
\begin{equation*}
	\left|\int_{\R^2}u_3\cdot\pd_3\pi_1\dx_h\right|
	+\left|\int_{\R^2}\pd_3u_3\cdot\pi_1\dx_h\right|\leq 3\left|\int_{\R^2}\pd_3u_3\cdot u_3^2\dx_h\right|\lec\norm{\pd_3\bm{u}}_{L^q}
	\norm{u_3}_{L^2_h}^{2-\frac3q}\norm{\nabla_h  u_3}_{L^2_h}^{\frac3q},
\end{equation*}
which leads to \eqref{pi1}.
\end{proof}
For $0<t<T$, set
\[
 F(t)\eqdef
 \begin{cases}
  1,&3<q<\infty,\\[3pt]
  \log\left( e+\norm{\bm{u}(t)}_{L^\infty_vL^2_h}^2\right),&q=\infty.
 \end{cases}
\]

\begin{lemma}\label{pressurelem1}
For  $3<q\leq \infty$ and any $\eps>0$, we have
\begin{equation}\label{piw}
 \left|\int_{\R^2} f\cdot\pd_3\pi_2\dx_h\right|
 \leq\eps\norm{\nabla_h f}_{L^2_h}^2+C_\eps\norm{\pd_3\bm{u}}_{L^q}^p
       \norm{\bm{u}}_{L^\infty_vL^2_h}^2 F(t),
\end{equation}
and
\begin{equation}\label{pipair}
 \left|\int_{\R^2}\pd_3u_3\cdot\pi_2\dx_h\right|
 \leq\eps\norm{\nabla_h\bm{u}}_{L^2_h}^2+
 C_\eps\norm{\pd_3\bm{u}}_{L^q}^p\norm{\bm{u}}_{L^\infty_vL^2_h}^2 F(t),
\end{equation}
for every $f(\cdot,x_3)\in H^1(\R^2)$ satisfying $|f|\leq |\bm{u}|$
on the given plane.
\end{lemma}

\begin{proof}
Since each term in $\pi_2$ contains a horizontal
derivative, it suffices to consider terms of the form $ \pd_a\pd_b(-\Delta)^{-1}(u_i u_j)$, where $a=1,2$ and $b,i,j=1,2,3$. Taking the Fourier transform, we obtain
\begin{equation}\label{laplace-heat}
 \pd_a\pd_b(-\Delta)^{-1}(u_i u_j)
=\int_0^\infty\pd_a Q(\tau)\dtau,
\end{equation}
where
\[
 Q(\tau)\eqdef\pd_b e^{\tau\Delta}(u_iu_j)
 =\int_{\R^3}\pd_b\Gamma(x-y,\tau)(u_iu_j)(y)\dy,
\]
and $\Gamma$ is the three-dimensional heat kernel. We claim that
\begin{equation}\label{pair1}
\left|\int_{\R^2}f\cdot\pd_3\nabla_hQ(\tau)\dx_h\right|\lesssim\tau^{-1-\frac{3}{2q}}
 \norm{\pd_3\bm{u}}_{L^q}\norm{\bm{u}}_{L^\infty_vL^2_h}
 \min\left\{\norm{f}_{L^2_h},\tau^{\frac12}\norm{\nabla_h f}_{L^2_h}\right\},
\end{equation}
and
\begin{equation}\label{pair2}
 \left|\int_{\R^2}\pd_3u_3\cdot \nabla_hQ(\tau)\dx_h\right|
\lec\tau^{-1-\frac{3}{2q}}
 \norm{\pd_3\bm{u}}_{L^q}\norm{\bm{u}}_{L^\infty_vL^2_h}
 \min\left\{\norm{\bm{u}}_{L^2_h},\tau^{\frac12}\norm{\nabla_h\bm{u}}_{L^2_h}\right\}.
\end{equation}
Actually, by using Young's inequality and the estimate of heat kernel, and then H\"older's inequality, we obtain
\begin{align*}
&\quad\ \left|\int_{\R^2}f\cdot\pd_3 \nabla_hQ(\tau)\dx_h\right|\\[3pt]
&\lesssim\min\left\{ \norm{f}_{L^2_h}\cdot\norm{\pd_3\nabla_hQ(\tau)}_{L^{\infty}_vL^{2}_h},\,\norm{\nabla_h f}_{L^2_h}\cdot\norm{\pd_3  Q(\tau)}_{L^{\infty}_vL^{2}_h}\right\}\\[3pt]
&\lec \tau^{-1-\frac{3}{2q}}\norm{\pd_3\left(u_iu_j\right)}_{L^q_vL^{\frac{2q}{q+2}}_h}\min\left\{\norm{f}_{L^2_h},\tau^{\frac12}\norm{\nabla_h f}_{L^2_h}\right\}\\[3pt]
&\lesssim \tau^{-1-\frac{3}{2q}}
\norm{\pd_3\bm{u}}_{L^q}\norm{\bm{u}}_{L^\infty_vL^2_h}
\min\left\{\norm{f}_{L^2_h},\tau^{\frac12}\norm{\nabla_h f}_{L^2_h}\right\},
\end{align*}
which leads to \eqref{pair1}. Let
\begin{equation*}
	Q_{0}(\tau)\eqdef \int_{\R^3}\pd_b\Gamma(x-y,\tau)\cdot(u_iu_j)(y_h,x_3)\dy=
	\begin{cases}
		\pd_b e^{\tau\Delta_h}(u_i u_j),&b=1,2,\\[3pt]
		0,&b=3 ,
	\end{cases}.
\end{equation*}
Analogously, by using divergence-free property, we get
\begin{align}\label{we0}
&\quad\ \left|\int_{\R^2}\pd_3u_3\cdot\nabla_hQ(\tau)\dx_h\right|\notag\\[3pt]
&\lec\left|\int_{\R^2}\pd_3u_3\cdot\nabla_hQ_0(\tau)\dx_h\right|+\left|\int_{\R^2}\divh\bm{u}_h\cdot\nabla_h\left(Q(\tau)-Q_0(\tau)\right)\dx_h\right|,
\end{align}
while by using \eqref{traceg}, the first term satisfies
\begin{align}\label{we1}
 &\quad\ \left|\int_{\R^2}\pd_3u_3\cdot\nabla_h Q_0(\tau)\dx_h\right|\notag\\[3pt]
 &\lec \norm{\pd_3\bm{u}}_{L^q}
 \norm{\nabla_h Q_0(\tau)}_{L^{q'}_h}^{1-\frac1q}
 \norm{\nabla_h^2 Q_0(\tau)}_{L^{q'}_h}^{\frac1q}\notag\\[3pt]
 &\lec\tau^{-1-\frac{3}{2q}}\norm{\pd_3\bm{u}}_{L^q}\min\left\{\norm{u_iu_j}_{L^1_h},\tau^{\frac12}\norm{\nabla_h\left(u_iu_j\right)}_{L^1_h}\right\}\notag\\[3pt]
 &\lec \tau^{-1-\frac{3}{2q}}\norm{\pd_3\bm{u}}_{L^q}
 \norm{\bm{u}}_{L^\infty_vL^2_h}
 \min\left\{\norm{\bm{u}}_{L^2_h},\tau^{\frac12}\norm{\nabla_h\bm{u}}_{L^2_h}\right\}.
\end{align}
For the second term, by using H\"older's inequality, we have
\begin{align*}
 \norm{(u_iu_j)(\cdot,y_3)
        -(u_iu_j)(\cdot,x_3)}_{L^{\frac{2q}{q+2}}_h}&\lec |x_3-y_3|^{1-\frac1q} \norm{\pd_3\left(u_iu_j\right)}_{L^q_vL^{\frac{2q}{q+2}}_h}\\[3pt]
        &\lec |x_3-y_3|^{1-\frac1q}\norm{\pd_3\bm{u}}_{L^q}\norm{\bm{u}}_{L^{\infty}_vL^2_h},
\end{align*}
which together with Young's inequality yields
\begin{align}\label{we2}
 &\quad\ \left|\int_{\R^2}\divh\bm{u}_h\cdot\nabla_h
     \left(Q(\tau)-Q_0(\tau)\right)\dx_h\right|\notag\\[3pt]
 &\lec\min\left\{
 \norm{\bm{u}}_{L^2_h}\norm{\nabla_h^2\left(Q(\tau)-Q_0(\tau)\right)}_{L^2_h},
 \norm{\nabla_h\bm{u}}_{L^2_h}\norm{\nabla_h\left(Q(\tau)-Q_0(\tau)\right)}_{L^2_h}\right\}\notag\\[3pt]
 &\lec\tau^{-1-\frac{3}{2q}}\norm{\pd_3\bm{u}}_{L^q}
 \norm{\bm{u}}_{L^\infty_vL^2_h}
 \min\left\{\norm{\bm{u}}_{L^2_h},\tau^{\frac12}\norm{\nabla_h \bm{u}}_{L^2_h}\right\}.
\end{align}
By substituting \eqref{we1} and \eqref{we2} into \eqref{we0}, we achieve \eqref{pair2}.

By integrating \eqref{pair1} and \eqref{pair2} in $\tau$, it is easy to verify that for $3<q<\infty$,
\begin{equation}\label{pair1finite}
\int_{0}^{\infty}\left|\int_{\R^2}f\cdot\pd_3\nabla_hQ(\tau)\dx_h\right|\dtau\lesssim
\norm{\pd_3\bm{u}}_{L^q}\norm{\bm{u}}_{L^\infty_vL^2_h}
\norm{f}_{L^2_h}^{1-\frac3q}\norm{\nabla_h f}_{L^2_h}^{\frac3q},
\end{equation}
and
\begin{equation}\label{pair2finite}
\int_{0}^{\infty}\left|\int_{\R^2}\pd_3u_3\cdot \nabla_hQ(\tau)\dx_h\right|\dtau
\lec
\norm{\pd_3\bm{u}}_{L^q}\norm{\bm{u}}_{L^\infty_vL^2_h}
\norm{\bm{u}}_{L^2_h}^{1-\frac3q}\norm{\nabla_h\bm{u}}_{L^2_h}^{\frac3q}.
\end{equation}
% ===================== EDIT 2 BEGIN =====================
% Exclude the zero case at the fixed time t before defining A.
For $q=\infty$, we may assume
$\norm{\pd_3\bm{u}(t)}_{L^\infty}>0$. Otherwise, $\bm{u}(t)$ is independent of $x_3$
and hence $\bm{u}(t)=0$ since $\bm{u}(t)\in L^2(\R^3)$.
In this case, both \eqref{piw} and \eqref{pipair} hold trivially.
We also use
% ===================== EDIT 2 END =======================
\begin{equation*}
	\left|\int_{\R^2}f\cdot\pd_3\nabla_hQ(\tau)\dx_h\right|
\lec \norm{f}_{L^2_h}
	\norm{\pd_3\nabla_hQ(\tau)}_{L^\infty_vL^2_h}\lec \tau^{-2}\norm{f}_{L^2_h}
	\norm{\bm{u}}_{L^\infty_vL^2_h}^2,
\end{equation*}
which together with \eqref{pair1} implies that
\begin{align}\label{pair1infty}
	&\quad\ \int_0^\infty\left|\int_{\R^2}
	f\cdot\pd_3\nabla_hQ(\tau)\dx_h\right|\dtau\notag\\[3pt]
	&\lec \norm{\pd_3\bm{u}}_{L^\infty}
	\norm{\bm{u}}_{L^\infty_vL^2_h}
	\left(\norm{\nabla_hf}_{L^2_h}\int_0^A\tau^{-\frac12}\dtau
	+\norm{f}_{L^2_h}\int_A^B\tau^{-1}\dtau\right)+\norm{f}_{L^2_h}
	\norm{\bm{u}}_{L^\infty_vL^2_h}^2
	\int_B^\infty\tau^{-2}\dtau\notag\\[3pt]
	&\lec \norm{\pd_3\bm{u}}_{L^\infty}^{\frac12}
	\norm{\bm{u}}_{L^\infty_vL^2_h}\norm{\nabla_hf}_{L^2_h}
	+\norm{\pd_3\bm{u}}_{L^\infty}
	\norm{\bm{u}}_{L^\infty_vL^2_h}\norm{f}_{L^2_h}F(t),
\end{align}
where we have taken
\[
A=\norm{\pd_3\bm{u}}_{L^\infty}^{-1},
\qquad B=A\mathrm{e}^{F(t)}=A(e+\norm{\bm{u}(t)}_{L^\infty_vL^2_h}^2).
\]
Similarly, by using divergence-free property, we obtain
\begin{equation*}
	\left|\int_{\R^2}\pd_3u_3\cdot\nabla_hQ(\tau)\dx_h\right|
	\lec \norm{\bm{u}}_{L^2_h}
	\norm{\nabla_h^2Q(\tau)}_{L^\infty_vL^2_h}\lec \tau^{-2}\norm{\bm{u}}_{L^2_h}
	\norm{\bm{u}}_{L^\infty_vL^2_h}^2,
\end{equation*}
which together with \eqref{pair2} yields
\begin{equation}\label{pair2infty}
 \int_0^\infty\left|\int_{\R^2}
	\pd_3u_3\cdot\nabla_hQ(\tau)\dx_h\right|\dtau\lec \norm{\pd_3\bm{u}}_{L^\infty}^{\frac12}
	\norm{\bm{u}}_{L^\infty_vL^2_h}
	\norm{\nabla_h\bm{u}}_{L^2_h}
	+\norm{\pd_3\bm{u}}_{L^\infty}
	\norm{\bm{u}}_{L^\infty_vL^2_h}^2F(t).
\end{equation}

Therefore, by using \eqref{laplace-heat}, \eqref{pair1finite}, \eqref{pair1infty} and the fact that $|f|\leq|\bm{u}|$, we get that for $3<q\leq \infty$,
\begin{align*}
	\left|\int_{\R^2} f\cdot\pd_3\pd_a\pd_b(-\Delta)^{-1}(u_i u_j)\dx_h\right|&\lec\int_0^\infty\left|\int_{\R^2}
	f\cdot\pd_3\pd_aQ(\tau)\dx_h\right|\dtau\\[3pt]
	&\leq \eps\norm{\nabla_h f}_{L^2_h}^2+C_\eps\norm{\pd_3\bm{u}}_{L^q}^p
	\norm{\bm{u}}_{L^\infty_vL^2_h}^2 F(t),
\end{align*}
which leads to \eqref{piw}. 

By using \eqref{laplace-heat}, \eqref{pair2finite} and \eqref{pair2infty}, we get that for $3<q\leq \infty$,
\begin{align*}
 \left|\int_{\R^2}\pd_3u_3\cdot\pd_a\pd_b(-\Delta)^{-1}(u_i u_j)\dx_h\right|&\lec \int_{0}^{\infty}\left|\int_{\R^2}\pd_3u_3\cdot \nabla_hQ(\tau)\dx_h\right|\dtau\\[3pt]
 &\leq \eps\norm{\nabla_h\bm{u}}_{L^2_h}^2+
 C_\eps\norm{\pd_3\bm{u}}_{L^q}^p\norm{\bm{u}}_{L^\infty_vL^2_h}^2 F(t),
\end{align*}
which leads to \eqref{pipair}. This completes the proof of Lemma \ref{pressurelem1}.
\end{proof}

\begin{lemma}[Pressure flux on horizontal planes]\label{pressureplanes}
For any $\eps>0$, we have
\begin{equation}\label{pressureflux}
 \left|\int_{\R^2}u_3\cdot\pd_3\pi\dx_h\right|
 +\left|\int_{\R^2}\pd_3u_3\cdot\pi\dx_h\right|
 \leq\eps\norm{\nabla_h\bm{u}}_{L^2_h}^2
 +C_\eps\norm{\pd_3\bm{u}}_{L^q}^p\norm{\bm{u}}_{L^\infty_vL^2_h}^2F(t).
\end{equation}
\end{lemma}

\begin{proof}
By combining \eqref{pi-decom}, \eqref{pi1}, \eqref{piw} and \eqref{pipair}, we conclude \eqref{pressureflux}.
\end{proof}

% ===================== EDIT 3 BEGIN =====================
% Motivate the choice of B before Lemma 2.5.
% ===================== EDIT 3a BEGIN ====================
% Define the auxiliary energy and identify its multiplier by the chain rule.
For $3<q<\infty$, estimating the last term in \eqref{energy2} requires
a bound on a time-weighted integral of $|u_3|^3$ over each horizontal
plane. To this end, we introduce an auxiliary energy of the form
\[
 \mathcal{E}_B(t,x_3)\eqdef
 \int_{\R^2}B(a(t),u_3(t,x))\dx_h.
\]
When we test the third component of \eqref{NS} with $B_r(a(t),u_3)$,
the time derivative contributes
\[
 \int_{\R^2} B_r(a(t),u_3)\pd_t u_3\dx_h
 =\pd_t\mathcal{E}_B(t,x_3)
 -a'(t)\int_{\R^2}B_a(a(t),u_3)\dx_h.
\]
% Identify the weight in (3.7) before matching the time derivative in (3.2).
For fixed $t$ and $0<s<t$, the left-hand side of \eqref{cubic} is
$\omega(s)\norm{u_3(s)}_{L_h^3}^3$, where $\omega(s)=((t-s)Y(s))^{-1/2}$.
To match this weight in the preceding identity at time $s$, we choose
$a$ so that $-a'(s)=\omega(s)$, as in \eqref{energy1}.
% EDIT 3a: State the initial cubic candidate before explaining its limitation.
A natural first choice is $B(a,r)=a|r|^3$, but for $a>0$
the corresponding multiplier $B_r(a,r)=3ar|r|$
grows quadratically in $r$. Hence no fixed constant $C>0$ can ensure
that $f=B_r(a,u_3)/C$ satisfies the pointwise bound $|f|\leq|\bm{u}|$
required in \eqref{piw}.
% ===================== EDIT 3a END ======================

We therefore seek an energy density of the form $B(a,r)=r^2\phi(a|r|)$
with $0\leq\phi\leq1$, so that the kinetic energy on each plane bounds
$\mathcal{E}_B$. We require $\phi(\xi)\sim\xi$ as $\xi\downarrow0$ to
retain the cubic behavior of $B$ for small $a|r|$, and
$\phi(\xi)\to1$ as $\xi\to\infty$ so that $B(a,r)\sim r^2$ for
large $a|r|$. Among linear fractional functions, these two conditions
uniquely determine $\phi(\xi)=\xi/(1+\xi)$.

% The multiplier and gradient bounds are explained after (2.22).
For this profile, $B_a=|r|^3+O(a|r|^4)$ as $a|r|\to0$.
With the time weight chosen in
Section~\ref{apriori}, the horizontal dissipation controls the quartic
remainder after integration in $x_h$, as shown in \eqref{cubic}.
% ===================== EDIT 3 END =======================

\begin{lemma}\label{trunclemma}
Let
\[
 B(a,r)\eqdef\frac{a|r|^3}{1+a|r|},\qquad a\geq0,\quad r\in\R.
\]
For any nonnegative $C^1$ function $a=a(t)$ on a time interval in $(0,T)$,
we have
\begin{equation}\label{truncation}
\left(\pd_t-\pd_3^2\right)\int_{\R^2}B(a,u_3)\dx_h
 -a'(t)\int_{\R^2}\frac{|u_3|^3}{(1+a|u_3|)^2}\dx_h\leq C\norm{\pd_3\bm{u}}_{L^q}^p
 \norm{\bm{u}}_{L^\infty_vL^2_h}^2F(t),
\end{equation}
where $C$ is independent of $a$.
\end{lemma}

\begin{proof}
With the decomposition of the pressure term in \eqref{pi-decom},
the third component of \eqref{NS} reads
\[
 (\pd_t-\Delta)u_3+\bm{u}_h\cdot\nabla_h u_3-u_3\pd_3u_3
 =-\pd_3\pi_2.
\]
Testing this equation against $B_r(a,u_3)$ and integrating by parts in
$x_h$, we obtain
\begin{align}\label{we3}
 &\quad\ (\pd_t-\pd_3^2)\int_{\R^2}B(a,u_3)\dx_h
 +\int_{\R^2}B_{rr}(a,u_3)|\nabla u_3|^2\dx_h
 -a'(t)\int_{\R^2}B_a(a,u_3)\dx_h\notag\\[3pt]
 &=\int_{\R^2}\pd_3u_3\cdot\left(u_3B_r(a,u_3)-B(a,u_3)\right)\dx_h
 -\int_{\R^2}B_r(a,u_3)\cdot\pd_3\pi_2\dx_h\notag\\[3pt]
 &=\int_{\R^2}\pd_3u_3\cdot g(u_3)^2\dx_h
 -\int_{\R^2}B_r(a,u_3)\cdot\pd_3\pi_2\dx_h,
\end{align}
where
\[
g(r)\eqdef\sqrt{rB_r(a,r)-B(a,r)}.
\]
By rewriting $B(a,r)=r^2\left(1-\frac{1}{1+a|r|}\right)$, a direct calculation gives
\begin{align*}
	&B_a(a,r)=\frac{|r|^3}{(1+a|r|)^2},\quad
	B_r(a,r)=r\left(2-\frac{1}{1+a|r|}-\frac{1}{\left(1+a|r|\right)^2}\right),\\[3pt]
	&B_{rr}(a,r)=2\left(1-\frac1{(1+a|r|)^3}\right),\qquad g^2(r)=r^2\left(1-\frac1{(1+a|r|)^2}\right),
\end{align*}
which implies that
\[
|g'(r)|^2
=\frac12 B_{rr}(a,r)
\left(1+\frac{1}{(1+a|r|)(2+a|r|)}\right)
\leq\frac34 B_{rr}(a,r).
\]
By applying \eqref{tracef} and using Young's inequality, we obtain
\begin{equation}\label{we4}
 \left|\int_{\R^2}\pd_3u_3\cdot g^2(u_3)\dx_h\right|
 \leq\eps\int_{\R^2}B_{rr}(a,u_3)|\nabla_hu_3|^2\dx_h
 +C_\eps\norm{\pd_3\bm{u}}_{L^q}^p\norm{u_3}_{L^2_h}^2.
\end{equation}
% ===================== EDIT 3b BEGIN ====================
% Apply (2.6) to the normalized multiplier and account for the factor 2.
Applying \eqref{piw} with $f=\frac12 B_r(a,u_3)$ and multiplying
both sides by $2$, we obtain
\begin{equation}\label{we5}
 \left|\int_{\R^2}B_r(a,u_3)\cdot\pd_3\pi_2\dx_h\right|
 \leq\eps\int_{\R^2}B_{rr}(a,u_3)|\nabla_hu_3|^2\dx_h
+C_\eps\norm{\pd_3\bm{u}}_{L^q}^p
 \norm{\bm{u}}_{L^\infty_vL^2_h}^2F(t).
\end{equation}
Here we used $|B_r(a,r)|\leq 2|r|$ to ensure that
$|f|\leq |u_3|\leq|\bm{u}|$. Moreover, $0\leq B_{rr}\leq 2$
gives
\[
 2|\nabla_h f|^2
 =\frac12 B_{rr}(a,u_3)^2|\nabla_h u_3|^2
 \leq B_{rr}(a,u_3)|\nabla_h u_3|^2.
\]
Choosing $0<\eps<\frac12$ in \eqref{we4} and \eqref{we5}, we absorb
both gradient terms into the dissipation in \eqref{we3} and obtain
\eqref{truncation}.
% ===================== EDIT 3b END ======================
\end{proof}

\section{Uniform control of kinetic energy on horizontal planes}\label{apriori}

\begin{lemma}\label{slicelemma}
Under \eqref{keyRC} with $3<q\leq\infty$, we have
\begin{equation}\label{slicebound}
 M\eqdef\sup_{0<t<T}\norm{\bm{u}(t)}_{L^\infty_vL^2_h}<\infty.
\end{equation}
\end{lemma}

\begin{proof}
Fix $0<t<T$ and for $0<s<t$, let
\[
 Y(s)\eqdef 1+\sup_{0<\tau <s}
 \norm{\bm{u}(\tau)}_{L^\infty_vL^2_h}^2, \quad a(s)\eqdef\int_s^t\frac{\dtau}{\sqrt{(t-\tau)Y(\tau)}}.
\]
Since $\bm{u}\in C([0,T);H^1(\R^3))$ and
$H^1(\R^3)\hookrightarrow L^\infty_vL^2_h$,
$Y$ is continuous and hence $a\in C^1((0,t))$. By the monotonicity of $Y$, we have
\[
-a'(s)=\frac1{\sqrt{(t-s)Y(s)}},\qquad
a(s)\leq2\sqrt{\frac{t-s}{Y(s)}}.
\]
By applying Lemma~\ref{trunclemma}, we have
\begin{equation}\label{energy1}
\left(\pd_s-\pd_3^2\right)\int_{\R^2}B(a,u_3)\dx_h
-a'(s)\int_{\R^2}\frac{|u_3|^3}{(1+a|u_3|)^2}\dx_h\leq C\norm{\pd_3\bm{u}}_{L^q}^p
\norm{\bm{u}}_{L^\infty_vL^2_h}^2F(s).
\end{equation}
Taking the scalar product of \eqref{NS} with $2\bm{u}$ and integrating
in $x_h$, we obtain
\begin{align}\label{energy2}
 &\quad\ \left(\pd_s-\pd_3^2\right)\norm{\bm{u}}_{L^2_h}^2
 +2\norm{\nabla\bm{u}}_{L^2_h}^2\notag\\[3pt]
 &=-\int_{\R^2}\pd_3u_3|\bm{u}|^2\dx_h
 -2\int_{\R^2}(\pi\pd_3u_3+u_3\pd_3\pi)\dx_h
 -2\int_{\R^2}u_3\bm{u}\cdot\pd_3\bm{u}\dx_h.
\end{align}
By using \eqref{tracef} and Lemma~\ref{pressureplanes}, we have
\begin{align}\label{slice1}
&\quad\ \left|\int_{\R^2}\pd_3u_3|\bm{u}|^2\dx_h\right|+
 \left|\int_{\R^2}u_3\cdot\pd_3\pi\dx_h\right|
+\left|\int_{\R^2}\pd_3u_3\cdot\pi\dx_h\right|\notag\\[3pt]
&\leq \frac{1}{10}\norm{\nabla_h\bm{u}}_{L^2_h}^2
+C\norm{\pd_3\bm{u}}_{L^q}^p\norm{\bm{u}}_{L^\infty_vL^2_h}^2F(s).
\end{align}
For $q=\infty$, the last term on the right-hand side
of \eqref{energy2} satisfies
\begin{equation}\label{slice2}
	\int_{\R^2}|u_3||\bm{u}||\pd_3\bm{u}|\dx_h\lec\norm{\pd_3\bm{u}}_{L^q}^p\norm{\bm{u}}_{L^\infty_vL^2_h}^2.
\end{equation}
For $3<q<\infty$, by the two-dimensional
Gagliardo--Nirenberg inequality, we have
\begin{equation*}
 \norm{u_3\bm{u}}_{L^{q'}_h}
 \leq
 \norm{u_3}_{L^3_h}^{\frac3q}\norm{\bm{u}}_{L^{\frac{2q-3}{q-2}}_h}^{2-\frac3q}\lec \norm{u_3}_{L^3_h}^{\frac3q}\norm{\bm{u}}_{L^2_h}^{2-\frac4q}
 \norm{\nabla_h\bm{u}}_{L^2_h}^{\frac1q},
\end{equation*}
which implies that
\begin{align}\label{flux}
 \int_{\R^2}|u_3||\bm{u}||\pd_3\bm{u}|\dx_h&\lec\norm{u_3}_{L^3_h}^{\frac3q}\norm{\bm{u}}_{L^2_h}^{2-\frac4q}
 \norm{\nabla_h\bm{u}}_{L^2_h}^{\frac1q}\norm{\pd_3\bm{u}}_{L^q_h}\notag\\[3pt]
 &\lec\norm{\nabla_h\bm{u}}_{L^2_h}^{\frac1q}
 \left(\frac{\norm{u_3}_{L^3_h}^3}{\sqrt{(t-s)Y(s)}}\right)^{\frac1q}
 \left((t-s)^{\frac p{2q}}Y(s)\norm{\pd_3\bm{u}}_{L^q_h}^p\right)^{\frac1p}.
\end{align}
By using $1\leq(1+a|u_3|)^{-2}+2a|u_3|$, the second factor in the last line  of \eqref{flux} satisfies
\begin{align}\label{cubic}
 \frac{\norm{u_3}_{L^3_h}^3}{\sqrt{(t-s)Y(s)}}
 &\leq-a'(s)\int_{\R^2}\frac{|u_3|^3}{(1+a|u_3|)^2}\dx_h
 +\frac4{Y(s)}\norm{u_3}_{L^4_h}^4\notag\\[3pt]
 &\leq-a'(s)\int_{\R^2}\frac{|u_3|^3}{(1+a|u_3|)^2}\dx_h
 +C\norm{\nabla_hu_3}_{L^2_h}^2,
\end{align}
where we used the two-dimensional Gagliardo--Nirenberg inequality in the last step. Thus we have that for $3<q<\infty$,
\begin{align}\label{slice3}
&\quad\ \int_{\R^2}|u_3||\bm{u}||\pd_3\bm{u}|\dx_h\notag\\[3pt]
&\leq \frac{1}{10}\left(\norm{\nabla_h\bm{u}}_{L^2_h}^2
-a'(s)\int_{\R^2}\frac{|u_3|^3}{(1+a|u_3|)^2}\dx_h\right)
+C(t-s)^{\frac p{2q}}Y(s)\norm{\pd_3\bm{u}}_{L^q_h}^p.
\end{align}

By combining energy estimates \eqref{energy1} and \eqref{energy2}, and then using \eqref{slice1}, \eqref{slice2} and \eqref{slice3} we obtain
\begin{equation}\label{coupled}
 \left(\pd_s-\pd_3^2\right)\left(\norm{\bm{u}}_{L^2_h}^2
 +\int_{\R^2}B(a,u_3)\dx_h\right)\lec Y(s)\left(F(s)\norm{\pd_3\bm{u}}_{L^q}^p
 +(t-s)^{\frac p{2q}}\norm{\pd_3\bm{u}}_{L^q_h}^p\right).
\end{equation}
Since $0\leq B(a,r)\leq r^2$ and
\[
 (t-s)^{\frac p{2q}}
 \left\|e^{(t-s)\pd_3^2}\norm{\pd_3\bm{u}(s)}_{L^q_h}^p\right\|_{L^\infty_v}
 \lec\left\|\norm{\pd_3\bm{u}(s)}_{L^q_h}^p\right\|_{L^{q/p}_v}
 =\norm{\pd_3\bm{u}(s)}_{L^q}^p,
\]
the one-dimensional heat estimate applied to \eqref{coupled} yields
\[
 \norm{\bm{u}(t)}_{L^\infty_vL^2_h}^2
 \leq2\norm{\bm{u}_0}_{L^\infty_vL^2_h}^2
 +C\int_0^t\norm{\pd_3\bm{u}(s)}_{L^q}^pY(s)F(s)\dd s.
\]
Taking the supremum in time, we infer
\[
 Y(t)\leq C+C\int_0^t\norm{\pd_3\bm{u}(s)}_{L^q}^pY(s)F(s)\dd s.
\]
Denote the right-hand side by $y(t)$. Since $Y\leq y$ and
$F\leq\log(\mathrm e+Y)$, we obtain
\[
 \frac{\dd}{\dd t}\log\log(\mathrm e+y(t))
 \leq C\norm{\pd_3\bm{u}(t)}_{L^q}^p.
\]
Hence \eqref{slicebound}.
\end{proof}

\section{Proof of Theorem~\texorpdfstring{\ref{main}}{1.1}}\label{last}
For $\frac32<q\leq3$, the conclusion follows from
\cite[Theorem~1]{CFZ}. For $3<q\leq \infty$, we first derive two energy inequalities for $\nabla\bm{u}$ and
$\nabla\bm{u}_h$, respectively.
\begin{lemma}\label{horizontal}
	For any $\eps>0$, we have
	\begin{equation}\label{fullenergy}
		\frac{\dd}{\dd t}\norm{\nabla\bm{u}}_{L^2}^2
		+\norm{\nabla^2\bm{u}}_{L^2}^2
		\leq C\norm{\pd_3\bm{u}}_{L^q}^p\norm{\nabla\bm{u}}_{L^2}^2
		+C_0M^4\norm{\nabla^2\bm{u}_h}_{L^2}^2
	\end{equation}
	and
	\begin{equation}\label{horizontalenergy}
		\frac{\dd}{\dd t}\norm{\nabla\bm{u}_h}_{L^2}^2
		+\norm{\nabla^2\bm{u}_h}_{L^2}^2
		\leq\eps\norm{\nabla^2\bm{u}}_{L^2}^2
		+C_\eps\norm{\pd_3\bm{u}}_{L^q}^p\norm{\nabla\bm{u}}_{L^2}^2,
	\end{equation}
where $M$ is defined in \eqref{slicebound}.
\end{lemma}

\begin{proof}
	Taking the scalar product of \eqref{NS} with $-\Delta\bm{u}$
	and integrating by parts, we obtain
	\[
	\frac12\frac{\dd}{\dd t}\norm{\nabla\bm{u}}_{L^2}^2
	+\norm{\nabla^2\bm{u}}_{L^2}^2
	=-\sum_{i,j,k=1}^3\int_{\R^3}
	\pd_k u_j\pd_j u_i\pd_k u_i\dx.
	\]
	The terms with $j=3$ or $k=3$ contain a vertical derivative.
	For $i,j,k=1,2$, it is easy to verify that
	\[
	\sum_{i,j,k=1}^2\pd_k u_j\pd_j u_i\pd_k u_i
	=-\pd_3u_3\left(|\nabla_h\bm{u}_h|^2
	-\det(\nabla_h\bm{u}_h)\right).
	\]
	Consequently,
	\begin{equation}\label{we6}
		\frac12\frac{\dd}{\dd t}\norm{\nabla\bm{u}}_{L^2}^2
		+\norm{\nabla^2\bm{u}}_{L^2}^2
		\lec\int_{\R^3}|\pd_3\bm{u}||\nabla\bm{u}|^2\dx
		+\int_{\R^3}|\nabla_h\bm{u}_h||\nabla_hu_3|^2\dx.
	\end{equation}
	By H\"older's and the Gagliardo--Nirenberg inequalities, we have
	\begin{align}\label{verticalterm}
		\int_{\R^3}|\pd_3\bm{u}||\nabla\bm{u}|^2\dx
		&\leq\norm{\pd_3\bm{u}}_{L^q}
		\norm{\nabla\bm{u}}_{L^{2q'}}^2\notag\\[3pt]
		&\lec\norm{\pd_3\bm{u}}_{L^q}
		\norm{\nabla\bm{u}}_{L^2}^{2-\frac3q}
		\norm{\nabla^2\bm{u}}_{L^2}^{\frac3q}.
	\end{align}
	On the other hand, by using the two-dimensional
	Gagliardo--Nirenberg inequality on each horizontal plane, we obtain
	\begin{align*}
	\int_{\R^2}|\nabla_h\bm{u}_h||\nabla_hu_3|^2\dx_h
		&\leq\norm{\nabla_h\bm{u}_h}_{L^2_h}
		\norm{\nabla_hu_3}_{L^4_h}^2\\[3pt]
		&\lec\norm{\bm{u}_h}_{L^2_h}^{\frac12}
		\norm{\nabla_h^2\bm{u}_h}_{L^2_h}^{\frac12}
		\norm{u_3}_{L^2_h}^{\frac12}
		\norm{\nabla_h^2u_3}_{L^2_h}^{\frac32}\\[3pt]
		&\lec M\norm{\nabla_h^2\bm{u}_h}_{L^2_h}^{\frac12}
		\norm{\nabla_h^2u_3}_{L^2_h}^{\frac32},
	\end{align*}
which implies that
	\begin{equation}\label{horizontalterm}
		\int_{\R^3}|\nabla_h\bm{u}_h||\nabla_hu_3|^2\dx
		\lec M\norm{\nabla_h^2\bm{u}_h}_{L^2}^{\frac12}
		\norm{\nabla_h^2u_3}_{L^2}^{\frac32}.
	\end{equation}
By substituting \eqref{verticalterm} and \eqref{horizontalterm}
 into \eqref{we6}, we conclude \eqref{fullenergy}.
	
	Next, taking the scalar product of the horizontal momentum
	equations with $-\Delta\bm{u}_h$ and integrating by parts,
	we obtain
	\begin{align*}
		&\quad\frac12\frac{\dd}{\dd t}\norm{\nabla\bm{u}_h}_{L^2}^2
		+\norm{\nabla^2\bm{u}_h}_{L^2}^2\\[3pt]
		&=-\sum_{i=1}^2\sum_{j,k=1}^3\int_{\R^3}
		\pd_k u_j\pd_j u_i\pd_k u_i\dx
		+\int_{\R^3}\nabla_h\pi\cdot\Delta\bm{u}_h\dx.
	\end{align*}
	As in the proof of \eqref{fullenergy}, we have
	\[
	\left|\sum_{i=1}^2\sum_{j,k=1}^3\int_{\R^3}
	\pd_k u_j\pd_j u_i\pd_k u_i\dx\right|
	\lec\int_{\R^3}|\pd_3\bm{u}||\nabla\bm{u}|^2\dx.
	\]
	For the pressure term, by using the divergence-free property
	and the equation for $\pi$, we obtain
	\begin{equation*}
		\int_{\R^3}\nabla_h\pi\cdot\Delta\bm{u}_h\dx
		=\int_{\R^3}\Delta\pi\cdot\pd_3u_3\dx=-\sum_{i,j=1}^3\int_{\R^3}
		\pd_i u_j\pd_j u_i\pd_3u_3\dx.
	\end{equation*}
	Consequently,
	\[
	\frac12\frac{\dd}{\dd t}\norm{\nabla\bm{u}_h}_{L^2}^2
	+\norm{\nabla^2\bm{u}_h}_{L^2}^2
	\lec\int_{\R^3}|\pd_3\bm{u}||\nabla\bm{u}|^2\dx,
	\]
	which together with \eqref{verticalterm} yields
	\eqref{horizontalenergy}.
\end{proof}

Let $K=1+C_0M^4$ and take $\eps=\frac1{2K}$ in
\eqref{horizontalenergy}. Multiplying \eqref{horizontalenergy}
by $K$ and adding the resulting inequality to \eqref{fullenergy},
we obtain
\begin{align*}
\frac{\dd}{\dd  t}\left(
	\norm{\nabla\bm{u}}_{L^2}^2
	+K\norm{\nabla\bm{u}_h}_{L^2}^2\right)
	+\frac12\norm{\nabla^2\bm{u}}_{L^2}^2
	+\norm{\nabla^2\bm{u}_h}_{L^2}^2\leq C_M\norm{\pd_3\bm{u}}_{L^q}^p
	\norm{\nabla\bm{u}}_{L^2}^2.
\end{align*}
It follows from \eqref{keyRC} and Gronwall's inequality that
\[
\sup_{0<t<T}\norm{\nabla\bm{u}(t)}_{L^2}^2
+\int_0^T\norm{\nabla^2\bm{u}(t)}_{L^2}^2\dd t<\infty.
\]
Together with the basic energy inequality, this gives a uniform
$H^1$ bound on $[0,T)$. The local $H^1$ theory therefore extends
$\bm{u}$ beyond $T$.
\qed

\section*{Acknowledgments}

The authors used ChatGPT to explore proof strategies and help draft
and revise the manuscript. The authors take full responsibility for
the content of this paper.

H. Chen was supported in part by Zhejiang Provincial Natural Science Foundation of China under grant~[LZ27A010003]. T. Zhang was supported in part by Zhejiang Provincial Natural Science Foundation of China under grant~[LZ25A010003].

\end{document}